\documentclass[a4paper,12pt]{amsart}
\usepackage{amsmath}
\usepackage{amssymb}
\usepackage{amscd}
\usepackage{mathrsfs}
\usepackage{url}
\usepackage[all]{xy}
\usepackage{graphicx}
\usepackage{tikz}
\usepackage{booktabs,tabularx,array,float}
\usetikzlibrary{arrows.meta,positioning,calc}
\usepackage[unicode,hidelinks]{hyperref}

\everymath{\displaystyle}
\theoremstyle{plain} %text of this environment is typesetted in italics
\newtheorem{theorem}{\indent\sc Theorem}[section]
\newtheorem{lemma}[theorem]{\indent\sc Lemma}
\newtheorem{corollary}[theorem]{\indent\sc Corollary}

\theoremstyle{definition} %text of this environment is typesetted in roman letters

\newtheorem{remark}[theorem]{\indent\sc Remark}

\numberwithin{equation}{section}
\DeclareMathOperator{\rank}{rank}

\newcommand{\ddc}{dd^{c}}
\newcommand{\dc}{d^{c}}
\newcommand{\ii}{\sqrt{-1}}

\definecolor{inkblue}{RGB}{30,75,113}
\definecolor{warmred}{RGB}{155,58,45}
\definecolor{paleblue}{RGB}{232,241,247}
\newcolumntype{L}{>{\raggedright\arraybackslash}X}
\tikzset{notebox/.style={draw=inkblue,fill=paleblue,rounded corners=2pt,
 align=center,inner sep=6pt,font=\small},
 noteedge/.style={-{Stealth[length=2mm]},semithick,draw=inkblue}}
\allowdisplaybreaks[1]

\hypersetup{pdftitle={Pseudoconvexity and Pseudoconcavity of Divisor Neighborhoods and Ueda Theory},
 pdfauthor={Takayuki Koike and Masakazu Takakura}}
\date{}

\begin{document}

\pagestyle{plain}
\thispagestyle{plain}
\raggedbottom

\title[Divisor Neighborhoods and Ueda Theory]
{Pseudoconvexity and Pseudoconcavity of Divisor Neighborhoods and Ueda Theory}

\author[Takayuki Koike and Masakazu Takakura]{Takayuki KOIKE$^{1}$ and Masakazu Takakura$^{2}$}
\address{ % First Author
$^{1}$ Division of Mathematics \\
Institute of Pure and Applied Sciences \\
University of Tsukuba \\
1-1-1 Tennodai, Tsukuba \\
Ibaraki 305-8571 \\
Japan 
}
\email{tkoike@math.tsukuba.ac.jp}
\address{% Second Author
$^{2}$ Department of Mathematical Sciences \\
Tokyo Metropolitan University \\
1-1 Minamiosawa, Hachioji-shi \\
Tokyo 192-0397, Japan
}
\email{takakura-masakazu@ed.tmu.ac.jp}
%%%%%%%%%%%%%%% footnote %%%%%%%%%%%%%%%%
\renewcommand{\thefootnote}{\fnsymbol{footnote}}
\footnote[0]{ %2020 MSC numbers
}
\footnote[0]{ %key words and phrases
}
\renewcommand{\thefootnote}{\arabic{footnote}}
%%%%%%%%%%%%%%%%%%%%%%%%%%%%%%%%%%%%%%%%%
\begin{abstract}
We study the complex analytic structure of neighborhoods of compact divisors
through pseudoconvexity, pseudoconcavity, and the growth of plurisubharmonic
functions on punctured neighborhoods.
We establish restrictions on an intersection number and on the unitary
flatness of the associated line bundle imposed by a single locally
pseudoconvex neighborhood in a K\"ahler manifold, and construct an elliptic
curve of Ueda class~$(\gamma)$ with a strongly pseudoconcave neighborhood
basis but no continuous plurisubharmonic function tending to $+\infty$
along the curve.
We also obtain a finite-type criterion from the growth and Levi rank of a
plurisubharmonic function, and characterize the Ueda type of a smooth curve
as the infimum of the possible growth exponents.
\end{abstract}

\maketitle

\section{Introduction}\label{sec:introduction}

In this paper, we study how pseudoconvexity, pseudoconcavity, and the growth
of plurisubharmonic functions constrain the complex analytic structure of
neighborhoods of a compact divisor.

A basic setting is that of a smooth compact curve $C$ in a nonsingular
complex surface $X$ such that the (holomorphic) normal bundle $N_{C/X}$ is \emph{unitary flat}, i.e., it admits local
holomorphic frames whose transition functions are locally constant and
have absolute value $1$. 
We denote by $[C]$ the line bundle associated with the divisor $C$. Note that $[C]|_C\cong N_{C/X}$.
In \cite{Ueda}, Ueda classified the complex analytic structures of neighborhoods of $C$ as follows. 
The pair $(C,X)$ is of \emph{infinite type} if the
transition functions of local defining functions for $C$ can be made
unitary linear to arbitrarily high finite order; otherwise it is of
\emph{finite type}, or class~$(\alpha)$.
Among infinite-type pairs, class~$(\beta)$ consists of those for which
$[C]$ is unitary flat on some neighborhood of $C$, and class~$(\gamma)$
consists of the remaining pairs. Here $(\beta)$ denotes the union of
Ueda's classes $(\beta')$ and $(\beta'')$
\cite[\S4, no.~1; \S5, no.~1]{Ueda}.

When the pair $(C, X)$ is of class~$(\beta)$, it is easy to see that $C$ admits a basis of neighborhoods whose boundaries are Levi-flat. 
For a finite-type curve, Ueda constructed functions that are strictly
plurisubharmonic on punctured neighborhoods and tend to $+\infty$ along
the curve, yielding a basis of strongly pseudoconcave neighborhoods
\cite[Theorem~1 and its corollary]{Ueda}.
For pairs of class~$(\gamma)$, much less is known in this direction.
To the authors' knowledge, the known examples of class~$(\gamma)$
essentially arise from Ueda's suspension construction
\cite[\S5, no.~4]{Ueda} (\emph{Ueda's example}), in which one of the monodromy maps is a
prescribed one-variable holomorphic germ with a Cremer fixed point
(see also \cite{KoikeForum,KoikeOgawa}). 
In our previous paper \cite[Theorem~1.1]{KoikeTakakura}, 
we showed that Ueda's examples of class~$(\gamma)$
admit no basis of locally pseudoconvex neighborhoods
\cite[Corollary~4.1]{KoikeTakakura}.

These considerations lead to the following questions.
Without assuming the existence of a holomorphic projection, does a single
locally pseudoconvex neighborhood already constrain the neighborhood
structure?
Can finite Ueda type be characterized by the existence of a neighborhood
whose boundary is strongly pseudoconcave at every point, or of a basis of
such neighborhoods?
What follows from the existence of a plurisubharmonic function tending to
$+\infty$ along the divisor, as in Ueda's construction in the finite-type
case?
We address the first and third questions without assuming a holomorphic
projection, with growth and Levi rank conditions in the third case.
We answer the second in the negative by constructing an example of
class~$(\gamma)$.

Throughout the paper, let $X$ be a connected complex manifold of dimension
$n\geq2$, and let $D\neq0$ be an effective divisor on $X$ whose reduced
support $Y:=\operatorname{Supp}D$ is compact and connected.
We allow $Y$ to be singular and reducible, and $D$ to have multiplicities.
Let $[D]\to X$ be the associated holomorphic line bundle,
let $s_D\in H^0(X,\mathcal O_X([D]))$ be its canonical section with zero
divisor $D$, and let $T_D$ denote the current of integration over $D$,
with multiplicities.

We first consider the existence of a single locally pseudoconvex
neighborhood.
Let $\Omega$ be a relatively compact domain in $X$ containing $Y$.
We say that $\Omega$ is \emph{locally pseudoconvex} if every
$p\in\partial\Omega$ has a coordinate neighborhood $U\subset X$ such that
$U\cap\Omega$ is Stein.

Suppose that $X$ carries a K\"ahler form $\omega$.
For a smooth Hermitian metric $h$ on $[D]$, set
\begin{equation}\label{intro:eq:degree}
 q_\omega(D):=
 \int_X T_D\wedge\frac{\ii}{2\pi}\Theta_h\wedge
                 \frac{\omega^{n-2}}{(n-2)!}.
\end{equation}
Since $T_D$ is a closed current with compact support and $d\omega=0$,
this number is independent of $h$.
When $n=2$, $q_\omega(D)$ is the self-intersection number of $D$
(see also \cite[\S2.1, \S3.1]{DNFS}).

\begin{theorem}\label{thm:pseudoconvex}
Let $X$ be a connected $n$-dimensional complex manifold with a K\"ahler
form $\omega$, and let $D\neq0$ be an effective divisor with compact
connected reduced support $Y$.
Suppose that $Y$ is contained in a relatively compact locally pseudoconvex
domain $\Omega\subset X$ such that
$X\setminus\overline\Omega\neq\emptyset$.
Then $q_\omega(D)\leq0$.
Moreover, $q_\omega(D)=0$ if and only if $[D]|_\Omega$ is unitary flat.
If $q_\omega(D)=0$, then, for a smooth flat metric $h$ on $[D]|_\Omega$,
\[
 v:=\log|s_D|_h^2\in\operatorname{PSH}(\Omega),\qquad
 \ddc v=T_D,
\]
and $Y$ admits a basis of neighborhoods in $\Omega$ with smooth
Levi-flat boundary.
\end{theorem}

Note that $c_1([D]|_Y)=0$ in $H^2(Y,\mathbb R)$ implies
$q_\omega(D)=0$.
Thus, if $[D]|_Y$ is unitary flat, a single locally pseudoconvex
neighborhood yields unitary flatness of $[D]$ on that neighborhood and a
basis of neighborhoods with Levi-flat boundary.
Note also that, when $n=2$, $Y=C$ for a compact non-singular connected curve $C\subset X$ with topologically trivial normal bundle, and $D=C$,  Theorem \ref{thm:pseudoconvex} implies that the pair $(C, X)$ is of class~$(\beta)$ if and only if $C$ admits a relatively compact locally pseudoconvex connected open neighborhood $\Omega\subset X$ such that
$X\setminus\overline\Omega\neq\emptyset$.

We next consider the relation between strongly pseudoconcave
neighborhoods and Ueda type.
The following result shows that the existence of a basis of such
neighborhoods does not imply finite type.

\begin{theorem}\label{thm:gamma}
There exist a noncompact connected complex surface $X$ and a smooth
elliptic curve $C\subset X$ satisfying all three of the following
conditions.
\begin{enumerate}
 \item $\deg N_{C/X}=0$, and $(C,X)$ belongs to Ueda's class~$(\gamma)$.
 \item For every open neighborhood $V\subset X$ of $C$, there is a
 relatively compact domain $U$ in $V$ containing $C$ whose boundary is
 $C^\infty$, connected, and strongly pseudoconcave at every point.
 \item For every open neighborhood $V\subset X$ of $C$ and every
 continuous function $\Phi:V\to(-\infty,+\infty]$ such that
 $\Phi|_{V\setminus C}$ is a plurisubharmonic function,
 $\Phi$ is bounded above on some neighborhood of $C$, where
 $(-\infty,+\infty]$ is equipped with its order topology, under which
 it is homeomorphic to $(0,1]$ with its usual topology.
\end{enumerate}
\end{theorem}

This example is obtained by varying the multiplier of the
one-variable holomorphic map in Ueda's suspension construction
\cite[\S5, no.~4]{Ueda} (see also \cite[Example~4.3]{KoikeForum}).
We select the example using the openness of the existence of strongly
pseudoconcave neighborhoods and the density of parameters giving finite
type.
The boundedness in (3) follows from
\cite[Theorem~1.5]{KoikeOgawa}.

The curve also has a K\"ahler neighborhood.
By Theorem~\ref{thm:pseudoconvex}, it admits no relatively compact
locally pseudoconvex neighborhood inside a sufficiently small
K\"ahler neighborhood.

Condition~(3) rules out any continuous plurisubharmonic function
$\Phi:V\setminus C\to\mathbb R$ tending to $+\infty$ along $C$:
its extension by $+\infty$ on $C$ would contradict (3).
Thus the boundaries of the strongly pseudoconcave neighborhoods cannot
be level sets of such a function.

For the third question, we impose a power-law upper bound and Levi rank
at least two on a smooth plurisubharmonic function tending to $+\infty$ along
the divisor.
To formulate this criterion for general divisors, we use trivializations
of a comparison line bundle on finite-order neighborhoods.
The first author constructed obstructions to such triviality for general
analytic subsets \cite[Remark~3.3, Lemma~3.4]{FPLB}.
Return to $X,D,Y$ as fixed above, and assume that $[D]|_Y$ is unitary
flat.
Fix its flat structure, a unitary flat extension $\widetilde N_D$
to a sufficiently small neighborhood of $Y$, and an isomorphism
$\widetilde N_D|_Y\simeq[D]|_Y$.
Such an extension exists because a sufficiently small neighborhood
of $Y$ deformation retracts onto $Y$
\cite[\S2, (4), Remark~3.3]{FPLB}.
Replacing $X$ by this neighborhood if necessary, consider the
comparison invertible sheaf
\[
 \mathcal P_D:=\mathcal O_X\bigl([D]\otimes\widetilde N_D^{-1}\bigr)
\]
(see also the proof of \cite[Proposition~6.4]{FPLB}).
Let $\mathcal I_Y\subset\mathcal O_X$ be the reduced ideal sheaf of $Y$,
and set
\[
 Y_m:=\bigl(Y,\mathcal O_X/\mathcal I_Y^{m+1}\bigr)
 \qquad(m\in\mathbb Z_{\geq0}),
\]
where the quotient is regarded as a sheaf on $Y$.
Fix a generating section $\tau_0$ of $\mathcal P_D|_Y$.
We say that $\mathcal P_D$ is of \emph{infinite type} if, for every
$m\geq0$, there is a generating section
\[
 \tau_m\in H^0(Y_m,\mathcal P_D|_{Y_m}),\qquad
 \tau_m|_Y=\tau_0.
\]
Otherwise, we say that $\mathcal P_D$ is of \emph{finite type}.
The generating sections may be chosen anew at each order.

When $n=2$ and $D=Y$ is smooth, the first order at which no generating
section extending $\tau_0$ exists is the usual Ueda type
$\operatorname{type}(Y,X)$.
In the infinite-type case, we set
$\operatorname{type}(Y,X):=+\infty$
\cite[Remark~3.3, Lemma~3.4]{FPLB}.
For such a curve of finite type $\ell$, Ueda constructed, for every
$b>\ell$, a smooth strictly plurisubharmonic function on a punctured
neighborhood whose growth is comparable to the $-b$ power of the distance
to the curve \cite[Theorem~1]{Ueda}.

Fix a smooth reference metric $h_{D,0}$ on $[D]$ and set
\[
 r_D:=|s_D|_{h_{D,0}}.
\]
When $D=Y$, we also write $r_Y$.
Changing the reference metric does not affect the growth condition
$O(r_D^{-b})$, since the ratio of the norms is bounded above and below
by positive constants near $Y$.
For a general divisor, $r_D$ is the norm of the canonical section,
rather than a distance.

\begin{theorem}\label{thm:finite_growth}
Let $D\neq0$ be an effective divisor on an $n$-dimensional complex
manifold $X$ $(n\geq2)$, with compact connected reduced support $Y$.
Assume that $[D]|_Y$ is unitary flat and that $Y$ has a K\"ahler
neighborhood.
Let the comparison invertible sheaf $\mathcal P_D$, the generating
section $\tau_0$, and the reference norm $r_D$ be as above.
Then the following hold.
\begin{enumerate}
 \item Suppose that a neighborhood $V$ of $Y$ admits a smooth
 plurisubharmonic function $\Phi$ on $V\setminus Y$ such that
 \[
  \Phi(p)\longrightarrow+\infty\quad(p\to Y),\qquad
  \operatorname{rank}_{\mathbb C}(\ddc\Phi)_p\geq2
  \quad(p\in V\setminus Y).
 \]
 If $\Phi\leq C r_D^{-b}$ sufficiently near $Y$ for some $b,C>0$,
 then, for some $m\geq1$, no generating section of
 $\mathcal P_D|_{Y_m}$ extends $\tau_0$.
 In particular, $\mathcal P_D$ is of finite type.
 \item If $n=2$ and $D=Y$ is smooth, then
 \[
 \operatorname{type}(Y,X)=
 \inf\left\{b>0\ \middle|\
 \begin{array}{l}
  \text{there exist a neighborhood }V\supset Y\text{ and}\\
  \Phi\in C^\infty(V\setminus Y,\mathbb R)\text{ such that}\\
  \ddc\Phi>0,\quad \Phi(p)\to+\infty\quad(p\to Y),\\
  \Phi=O(r_Y^{-b})\quad(p\to Y)
 \end{array}\right\}.
 \]
 The infimum of the empty set is understood to be $+\infty$.
\end{enumerate}
\end{theorem}

Theorem~\ref{thm:finite_growth}(1) applies to divisors with singularities
and multiplicities, beyond Ueda's original examples.
Part~(2) combines (1) with Ueda's growth theorems and expresses the
type as an infimum of growth exponents in both the finite- and
infinite-type cases.

In \S\ref{sec:trace}, we prove Theorem~\ref{thm:pseudoconvex} by solving
a Dirichlet problem that makes the curvature trace zero and comparing
the integral of its square with $q_\omega(D)$.
In \S\ref{gamma:section}, we construct the example in
Theorem~\ref{thm:gamma} from a holomorphic family of suspensions.
In \S\ref{growth:section}, finite-order trivializations yield metrics
whose curvature vanishes to high order; integral estimates for
plurisubharmonic functions then prove Theorem~\ref{thm:finite_growth}.

\vskip3mm
We use the following notation and conventions.
\begin{itemize}
\item We write $\mathbb C^*:=\mathbb C\setminus\{0\}$ and
$\mathrm U(1):=\{t\in\mathbb C\mid |t|=1\}$.
\item For open subsets $U,V$ of the same complex manifold,
$U\Subset V$ means that $\overline U$ is a compact subset of $V$.
\item For an open set $U$, $C^\infty(U,\mathbb R)$ denotes the space of
smooth real-valued functions, and $C_c^\infty(U,\mathbb R)$ its subspace
of compactly supported functions.
We write $\operatorname{PSH}(U)$ for the space of
$[-\infty,+\infty)$-valued plurisubharmonic functions on $U$.
\item For a complex space $Z$, $\mathcal O_Z$ denotes its structure sheaf.
For a holomorphic line bundle $L$ on $Z$, we write $\mathcal O_Z(L)$
for its sheaf of holomorphic sections, distinguishing the bundle from
the sheaf.
For a divisor $D$, $\mathcal O_X(D)$ means $\mathcal O_X([D])$.
Global sections of a sheaf $\mathcal F$ are denoted by
$H^0(Z,\mathcal F)=\Gamma(Z,\mathcal F)$.
The group $H^2(Y,\mathbb R)$ is singular cohomology with real coefficients.
The sheaf of smooth $(p,q)$-forms on a complex manifold $X$ is denoted
by $\mathcal A_X^{p,q}$.
\item We write $T_M$ for the holomorphic tangent bundle of a complex
manifold $M$.
For a smooth complex submanifold $Z\subset M$, its holomorphic normal
bundle is $N_{Z/M}:=T_M|_Z/T_Z$.
\item For an effective divisor $D$ on an $n$-dimensional complex
manifold $X$, we write $Y:=\operatorname{Supp}D$ for its reduced
support and $[D]$ for the associated holomorphic line bundle.
The canonical section
$s_D\in H^0(X,\mathcal O_X([D]))$ has zero divisor $D$,
and $T_D$ is the integration current, with multiplicities.
\item The number $q_\omega(D)$ is defined in
\eqref{intro:eq:degree}.
For $n=2$, it is the self-intersection number of $D$.
\item We write $\mathcal I_D:=\mathcal O_X(-D)\subset\mathcal O_X$
for the invertible ideal sheaf of $D$, and
$\mathcal I_Y\subset\mathcal O_X$ for the reduced ideal sheaf of $Y$.
We set $Y_m:=\bigl(Y,\mathcal O_X/\mathcal I_Y^{m+1}\bigr)$
for $m\in\mathbb Z_{\geq0}$, regarding the quotient as a sheaf on $Y$.
\item In the setting preceding Theorem~\ref{thm:finite_growth},
$\widetilde N_D$ is the chosen unitary flat extension of $[D]|_Y$, and
$\mathcal P_D=\mathcal O_X([D]\otimes\widetilde N_D^{-1})$ is the
corresponding comparison invertible sheaf.
If $n=2$ and $D=Y$ is smooth, $\operatorname{type}(Y,X)$ denotes the
usual Ueda type, with value $+\infty$ in the infinite-type case.
\item We write $r_D:=|s_D|_{h_{D,0}}$ for the norm of the canonical
section with respect to the smooth reference Hermitian metric
$h_{D,0}$ fixed before Theorem~\ref{thm:finite_growth}.
When $D=Y$, we also write $r_Y$.
\item \begin{samepage}Our normalizations for the differential operators
and curvature are
\[
 \dc=\frac{\partial-\bar\partial}{4\pi\ii},\qquad
 \ddc=\frac{\ii}{2\pi}\partial\bar\partial,\qquad
 c_1(L)=\left[\frac{\ii}{2\pi}\Theta_h\right].
\]
Here $h$ is a smooth Hermitian metric on a holomorphic line bundle $L$
over a complex manifold, and $\ii\Theta_h$ is its real $(1,1)$
curvature form.
For a local holomorphic frame $e$, we set
$\Theta_h=-\partial\bar\partial\log|e|_h^2$.
The notation $c_1([D]|_Y)$ means the image in real cohomology of the
first Chern class of the restricted line bundle on the possibly
singular space $Y$.\end{samepage}
\item For a real $(1,1)$-form $A$, the inequalities $A\geq0$ and
$A>0$ mean semipositivity and positive definiteness, respectively,
and $\operatorname{rank}_{\mathbb C}A$ is the rank of the corresponding
Hermitian form.
A smooth real-valued function $\Phi$ is plurisubharmonic if and only
if $\ddc\Phi\geq0$, and strictly plurisubharmonic if and only if
$\ddc\Phi>0$.
Boundary Levi forms are computed using defining functions that are
negative inside the domain.
\item If a K\"ahler form $\omega$ is fixed on an open subset of $X$,
we denote the complex structure of $X$ by $J$ and define the associated
real Riemannian metric by
$g_\omega(\xi,\eta):=\omega(\xi,J\eta)$ for real tangent vectors
$\xi,\eta$.
The notation $|\cdot|_\omega$ denotes the corresponding pointwise norm.
We also set
\[
 dV_\omega:=\frac{\omega^n}{n!},\qquad
 B_\omega:=\frac{\omega^{n-2}}{(n-2)!},
\]
where $n=\dim_{\mathbb C}X$ and powers of forms are exterior powers.
\item For a $(1,1)$-form $A$, $\Lambda_\omega A$ is its trace with
respect to $\omega$.
The Laplacian on functions is
$\Delta_\omega:=\operatorname{div}_{g_\omega}\nabla_{g_\omega}$.
\item For an open set $U$ equipped with the fixed K\"ahler metric
$\omega$, $W^{1,2}(U,\mathbb R)$ denotes the Sobolev space of real-valued
$L^2$ functions whose first weak derivatives are in $L^2$, and
\[
 W^{1,2}_0(U,\mathbb R)
 :=\overline{C_c^\infty(U,\mathbb R)}^{\,W^{1,2}(U,\mathbb R)}.
\]
The $L^2$ norms of functions and differential forms are also taken
with respect to $\omega$.
\item We equip $(-\infty,+\infty]=\mathbb R\cup\{+\infty\}$ with the
order topology having $+\infty$ as its largest element; this space is
homeomorphic to $(0,1]$ with its usual topology.
For a function on a punctured neighborhood of $Y$, the notation
$\Phi(p)\to+\infty$ as $p\to Y$ means divergence along every sequence
approaching $Y$.
\item For positive functions $f,g$, we write $f\asymp g$ if
$cg\leq f\leq Cg$ on the specified set for some positive constants
$c,C$.
In $\asymp_\mu$, these constants may depend on $\mu$.
The notation $f=O(r_D^{-b})$ as $p\to Y$ means that
$|f|\leq C r_D^{-b}$ sufficiently near $Y$ for some $C>0$.
\end{itemize}

\vskip3mm
{\bf Acknowledgment. } 
The first author is supported by the Grant-in-Aid for Scientific Research C (23K03119) from JSPS. 
The second author is supported by JST SPRING, Japan Grant Number JPMJSP2156.

\vskip3mm
\noindent{\bf AI usage statement. }
The problems considered in this paper were formulated by the authors, and the
arguments at the core of the proofs of the main results were provided by
ChatGPT Astra 6.3 (OpenAI).
The authors developed the presentation and the proof strategies through
discussions with ChatGPT Astra 6.3 (OpenAI).
The authors are responsible for the correctness of the mathematical statements
and proofs.

\section{A single locally pseudoconvex neighborhood}\label{sec:trace}

In this section, we consider the $n$-dimensional K\"ahler manifold $(X,\omega)$
and the data $D,Y,\Omega$ of Theorem~\ref{thm:pseudoconvex}.
We use $\Lambda_\omega,\Delta_\omega,B_\omega,dV_\omega$ with the conventions
at the end of Section~\ref{sec:introduction}.
Note that the K\"ahler condition gives $dB_\omega=0$, and our normalization of $\dc$ yields
\begin{equation}\label{trace:eq:laplacian}
 \Delta_\omega=4\pi\Lambda_\omega\ddc.
\end{equation}

We include a short variational proof of the following standard result for
the reader's convenience (cf.~\cite[Theorem~8.3]{GilbargTrudinger}).

\begin{lemma}\label{trace:lem:dirichlet}
For every $F\in L^2(\Omega,\mathbb R)$, there is a unique weak solution of
\[
 \Delta_\omega f=F,\qquad f\in W^{1,2}_0(\Omega,\mathbb R).
\]
If $F\in C^\infty(\Omega,\mathbb R)$, then
$f\in C^\infty(\Omega,\mathbb R)$.
\end{lemma}

\begin{proof}
Since $X\setminus\overline\Omega\ne\emptyset$, there is a proper relatively
compact domain with smooth boundary containing $\overline\Omega$.
Applying the Poincar\'e inequality to the zero extension to this domain shows
that $W^{1,2}_0(\Omega,\mathbb R)$ is a Hilbert space with respect to the
gradient inner product.
The Riesz representation theorem gives a unique $f$ satisfying
\[
 \int_\Omega\langle df,d\psi\rangle_{g_\omega}\,dV_\omega
 =-\int_\Omega F\psi\,dV_\omega
 \qquad\bigl(\psi\in W^{1,2}_0(\Omega,\mathbb R)\bigr).
\]
When $F$ is smooth, interior regularity in local coordinates
\cite[Corollary~8.11]{GilbargTrudinger} gives the last assertion.
\end{proof}

For a real $(1,1)$-form $A$, the pointwise identity
\begin{equation}\label{trace:eq:quadratic}
 A^2\wedge B_\omega
 =\bigl((\Lambda_\omega A)^2-|A|_\omega^2\bigr)dV_\omega
\end{equation}
follows by diagonalizing $A$ in a unitary frame for $\omega$.
This identity and local pseudoconvexity give the following result.

\begin{lemma}\label{trace:lem:hessian}
Suppose that $\Omega$ is locally pseudoconvex and that
\[
 f\in W^{1,2}_0(\Omega,\mathbb R)\cap C^\infty(\Omega,\mathbb R),
 \qquad \Delta_\omega f\in L^2(\Omega,\mathbb R).
\]
Then $\ddc f\in L^2(\Omega,\omega)$ and
\begin{equation}\label{trace:eq:hessian-positive}
 \int_\Omega(\ddc f)^2\wedge B_\omega\geq0.
\end{equation}
\end{lemma}

\begin{proof}
First suppose that $\partial\Omega$ is smooth and that $f$ is smooth up to
the boundary. Choose a boundary defining function $r$ with $r<0$ in the interior.
Since $f=0$ on the boundary, we can write $df=a\,dr$ there.
Stokes' formula and $dB_\omega=0$ give
\[
 \begin{aligned}
 \int_\Omega(\ddc f)^2\wedge B_\omega
 &=\int_{\partial\Omega}\dc f\wedge\ddc f\wedge B_\omega\\
 &=\int_{\partial\Omega}a^2\dc r\wedge\ddc r\wedge B_\omega\geq0.
 \end{aligned}
\]
The last inequality follows because $\dc r(J\nu)>0$ for the outward normal
$\nu$ and the restriction of $\ddc r$ to the complex tangent space is
semipositive.
Moreover, \eqref{trace:eq:laplacian} and \eqref{trace:eq:quadratic} yield
\begin{equation}\label{trace:eq:smooth-hessian}
 \|\ddc f\|_{L^2(\Omega,\omega)}^2
 \leq\frac1{(4\pi)^2}\|\Delta_\omega f\|_{L^2(\Omega,\omega)}^2.
\end{equation}

In the general case, local pseudoconvexity and the compactness of
$\overline\Omega$ allow us to choose a finite cover $\{V_j\}_{j=1}^N$
of $\overline\Omega$ by Stein coordinate neighborhoods such that each $V_j$
is relatively compact in $X$ and $V_j\cap\Omega$ is Stein.
Choose a nonnegative smooth partition of unity $\{\varphi_j\}_{j=1}^N$
subordinate to this cover. More precisely, after extending each
$\varphi_j\in C_c^\infty(V_j,\mathbb R)$ by zero, we have
$\textstyle\sum_{j=1}^N\varphi_j=1$ on a neighborhood of $\overline\Omega$.
By Lemma~\ref{trace:lem:local-hessian} below, for each $j$ we have
\[
 \sqrt{\varphi_j}\,\ddc f\in L^2(\Omega\cap V_j,\omega)
\]
and
\[
 \int_{\Omega\cap V_j}\varphi_j(\ddc f)^2\wedge B_\omega
 \geq-\int_{\Omega\cap V_j}
 df\wedge\dc f\wedge\ddc\varphi_j\wedge B_\omega.
\]
Thus
\[
 \|\ddc f\|_{L^2(\Omega,\omega)}^2
 =\sum_{j=1}^N
 \|\sqrt{\varphi_j}\,\ddc f\|_{L^2(\Omega\cap V_j,\omega)}^2<\infty.
\]
The integrand on the right-hand side of each local inequality is absolutely
integrable because $df\in L^2(\Omega,\omega)$ and $\ddc\varphi_j$ is bounded.
Summing these inequalities gives
\[
 \begin{aligned}
 \int_\Omega(\ddc f)^2\wedge B_\omega
 &\geq-\int_\Omega df\wedge\dc f\wedge
 \left(\sum_{j=1}^N\ddc\varphi_j\right)\wedge B_\omega=0.
 \end{aligned}
\]
\end{proof}

\begin{lemma}\label{trace:lem:local-hessian}
Suppose that $f$ satisfies the assumptions of Lemma~\ref{trace:lem:hessian}.
Let $V\Subset X$ be a coordinate neighborhood such that $U:=V\cap\Omega$
is Stein, and let $\varphi\in C_c^\infty(V,\mathbb R)$ with $\varphi\geq0$.
Then $\sqrt\varphi\,\ddc f\in L^2(U,\omega)$ and
\begin{equation}\label{trace:eq:local-hessian}
 \int_U\varphi(\ddc f)^2\wedge B_\omega
 \geq-\int_U df\wedge\dc f\wedge\ddc\varphi\wedge B_\omega.
\end{equation}
\end{lemma}

\begin{proof}
Choose $\chi\in C_c^\infty(V,\mathbb R)$ equal to $1$ on a neighborhood of
$\operatorname{supp}\varphi$, and set $u:=\chi f$.
Multiplying a $C_c^\infty(\Omega,\mathbb R)$ approximation to $f$ by $\chi$
shows that $u\in W^{1,2}_0(U,\mathbb R)$.
Moreover,
\[
 F:=\Delta_\omega u
 =\chi\Delta_\omega f
   +2\langle d\chi,df\rangle_{g_\omega}+f\Delta_\omega\chi
 \in L^2(U,\mathbb R)\cap C^\infty(U,\mathbb R).
\]

Using regular sublevel sets of a smooth strictly plurisubharmonic exhaustion
function on the Stein open set $U$ \cite[Chapter~I, Theorem~(6.18)]{Demailly},
we exhaust $U$ by open sets $U_k\Subset U$ ($k=1,2,\ldots$) with smooth
strongly pseudoconvex boundary, where $U_k\nearrow U$.
Applying the proof of Lemma~\ref{trace:lem:dirichlet} to $U_k$, we solve
\[
 \Delta_\omega u_k=F\quad\text{on }U_k,\qquad
 u_k\in W^{1,2}_0(U_k,\mathbb R).
\]
Boundary regularity \cite[Theorem~8.13]{GilbargTrudinger} gives
$u_k\in C^\infty(\overline{U_k},\mathbb R)$.
Extension by zero gives the inclusion
$W^{1,2}_0(U_k,\mathbb R)\subset W^{1,2}_0(U,\mathbb R)$. We then have
\[
 \int_U\langle d(u-u_k),d\psi\rangle_{g_\omega}\,dV_\omega=0
 \qquad\bigl(\psi\in W^{1,2}_0(U_k,\mathbb R)\bigr).
\]
Thus $u_k$ is the orthogonal projection of $u$ with respect to the gradient
inner product. Since $\textstyle\bigcup_kW^{1,2}_0(U_k,\mathbb R)$ is dense in
$W^{1,2}_0(U,\mathbb R)$, the Poincar\'e inequality yields
\begin{equation}\label{trace:eq:dirichlet-convergence}
 u_k\longrightarrow u\quad\text{in }W^{1,2}(U,\mathbb R).
\end{equation}

Let $A_k$ be the extension by zero of $\ddc u_k$ to $U$ as a differential form.
Applying the estimate \eqref{trace:eq:smooth-hessian} for the smooth case to
$U_k,u_k$ gives
\[
 \|A_k\|_{L^2(U,\omega)}\leq\frac1{4\pi}\|F\|_{L^2(U,\omega)}.
\]
After passing to a subsequence, $A_k$ converges weakly.
Every compact subset of $U$ is contained in $U_k$ for all sufficiently large
$k$. Thus the distributional convergence given by
\eqref{trace:eq:dirichlet-convergence} identifies the weak limit as $\ddc u$.
Hence $\ddc u\in L^2(U,\omega)$. Since $u=f$ on a neighborhood of
$\operatorname{supp}\varphi\cap\Omega$, the required weighted
$L^2$ integrability follows.

Writing $\mathbf1_{U_k}$ for the characteristic function of $U_k$, we have
\[
 \Lambda_\omega A_k=\frac{\mathbf1_{U_k}F}{4\pi}
 \longrightarrow\frac{F}{4\pi}
 \quad\text{in }L^2(U,\mathbb R).
\]
Using this strong convergence and the weak lower semicontinuity of the norm
in \eqref{trace:eq:quadratic} gives
\begin{equation}\label{trace:eq:limsup}
 \int_U\varphi(\ddc u)^2\wedge B_\omega
 \geq\limsup_k\int_{U_k}\varphi(\ddc u_k)^2\wedge B_\omega.
\end{equation}
On the other hand, integration by parts using $u_k=0$ on $\partial U_k$ and
$\ddc(u_k^2)=2u_k\ddc u_k+2du_k\wedge\dc u_k$ gives
\[
 \begin{aligned}
 \int_{U_k}\varphi(\ddc u_k)^2\wedge B_\omega
 &=\int_{\partial U_k}\varphi\,\dc u_k\wedge\ddc u_k\wedge B_\omega\\
 &\quad-\int_{U_k}du_k\wedge\dc u_k\wedge\ddc\varphi\wedge B_\omega\\
 &\geq-\int_{U_k}du_k\wedge\dc u_k\wedge\ddc\varphi\wedge B_\omega.
 \end{aligned}
\]
The boundary term is nonnegative by the calculation for the smooth case in
Lemma~\ref{trace:lem:hessian}. By \eqref{trace:eq:dirichlet-convergence},
the right-hand side converges to
$-\int_Udu\wedge\dc u\wedge\ddc\varphi\wedge B_\omega$.
Together with \eqref{trace:eq:limsup} and the fact that $\chi=1$ near
$\operatorname{supp}\varphi$, this proves \eqref{trace:eq:local-hessian}.
\end{proof}

\begin{proof}[Proof of Theorem~\ref{thm:pseudoconvex}]
Choose a smooth Hermitian metric $h_0$ on $[D]$ such that
$|s_D|_{h_0}^2=1$ outside a relatively compact neighborhood of $Y$ in $\Omega$.
Such a metric is obtained by using a cutoff near $Y$ to interpolate between
the weights of an arbitrary smooth metric and the metric that makes $s_D$
have unit length.
Then $t:=\log|s_D|_{h_0}^2$ is a locally integrable function with compact
support in $\Omega$, and the Poincar\'e--Lelong formula
\cite[Chapter~V, (13.2)]{Demailly} reads
\begin{equation}\label{trace:eq:poincare-lelong}
 \ddc t=T_D-\frac{\ii}{2\pi}\Theta_{h_0}.
\end{equation}
The curvature $\ii\Theta_{h_0}$ also has compact support in $\Omega$.
Integration by parts using $d(\ii\Theta_{h_0})=0$ and $dB_\omega=0$ yields
\begin{equation}\label{trace:eq:intersection}
 \begin{aligned}
 \int_\Omega(\ii\Theta_{h_0})^2\wedge B_\omega
   &=(2\pi)^2q_\omega(D),\\
 \int_\Omega\ii\Theta_{h_0}\wedge\ddc f\wedge B_\omega&=0
 \qquad\bigl(f\in C^\infty(\Omega,\mathbb R)\bigr).
 \end{aligned}
\end{equation}
The first equality follows by wedging \eqref{trace:eq:poincare-lelong} with
$\ii\Theta_{h_0}\wedge B_\omega$ and integrating.

By Lemma~\ref{trace:lem:dirichlet}, we solve
\[
 \Delta_\omega f=2\Lambda_\omega(\ii\Theta_{h_0}),\qquad
 f\in W^{1,2}_0(\Omega,\mathbb R)\cap C^\infty(\Omega,\mathbb R).
\]
Set $h=e^fh_0$. Then
\begin{equation}\label{trace:eq:corrected-curvature}
 \ii\Theta_h=\ii\Theta_{h_0}-2\pi\ddc f,
 \qquad\Lambda_\omega(\ii\Theta_h)=0.
\end{equation}
Lemma~\ref{trace:lem:hessian} gives $\ddc f\in L^2(\Omega,\omega)$.
Moreover, \eqref{trace:eq:quadratic} implies
\[
 (\ii\Theta_h)^2\wedge B_\omega
 =-|\ii\Theta_h|_\omega^2dV_\omega.
\]
Combining \eqref{trace:eq:intersection} and
\eqref{trace:eq:corrected-curvature}, we obtain
\begin{equation}\label{trace:eq:energy}
 \begin{aligned}
 -q_\omega(D)
 &=\frac1{(2\pi)^2}\|\ii\Theta_h\|_{L^2(\Omega,\omega)}^2
   +\int_\Omega(\ddc f)^2\wedge B_\omega\\
 &\geq\frac1{(2\pi)^2}\|\ii\Theta_h\|_{L^2(\Omega,\omega)}^2.
 \end{aligned}
\end{equation}
This proves $q_\omega(D)\leq0$.
If $q_\omega(D)=0$, then $\ii\Theta_h=0$.
In this case, the metric weights in local holomorphic frames are
pluriharmonic, so each frame can be multiplied by a holomorphic factor
to have unit length. The transition functions between these frames are
constants of absolute value $1$, and hence $[D]|_\Omega$ is unitary flat.
Conversely, if $[D]|_\Omega$ is unitary flat, computing $q_\omega(D)$
with a flat metric gives $q_\omega(D)=0$.

When $q_\omega(D)=0$, the Poincar\'e--Lelong formula gives
\[
 v:=\log|s_D|_h^2\in\operatorname{PSH}(\Omega),\qquad
 \ddc v=T_D,
\]
and $v$ is pluriharmonic on $\Omega\setminus Y$.
Finally, set $\rho:=|s_D|_h^2$ and choose an arbitrarily small neighborhood
$Y\subset U\Subset\Omega$.
By Sard's theorem, we can choose
$0<\varepsilon<\min_{\partial U}\rho$ to be a regular value of
$\rho|_{U\setminus Y}$.
Let $V_\varepsilon$ be the connected component of
$\{x\in U:\rho(x)<\varepsilon\}$ containing $Y$.
Since $Y$ is connected, this component is unique, and
$V_\varepsilon\Subset U$.
Its boundary is a smooth compact real hypersurface and is Levi flat,
since it is a level set of the pluriharmonic function $\log\rho$.
As $U$ can be taken arbitrarily small, this gives the required basis
of neighborhoods.
\end{proof}

\begin{remark}\label{intro:nonkahler}
ChatGPT has suggested an approach to removing the K\"ahler assumption,
but the authors have not verified this point.
\end{remark}

\section{Elliptic curves of \texorpdfstring{class~$(\gamma)$}{class (gamma)} with a basis of strongly pseudoconcave neighborhoods}\label{gamma:section}

To show Theorem~\ref{thm:gamma}, consider the elliptic curve
\[
 E:=\mathbb C/(\mathbb Z+\sqrt{-1}\mathbb Z)
\]
and choose a sufficiently small open annulus $S\subset\mathbb C^*$ containing the unit circle $\mathrm U(1)$.
For each $\lambda\in S$, consider the germ at the origin of the polynomial
\[
 f_\lambda:\mathbb C\longrightarrow\mathbb C,\qquad
 f_\lambda(w):=\lambda w+w^2
\]
which fixes the origin.
Ueda's suspension construction~\cite[\S5, no.~4]{Ueda}, in the parameterized form
described in~\cite[Example~4.3]{KoikeForum}, gives
a complex threefold $\mathcal X$, a holomorphic submersion
$\pi:\mathcal X\to S$, and a smooth divisor
$\mathcal C\subset\mathcal X$ with $\mathcal C\cong E\times S$.
Under this identification, $\pi|_{\mathcal C}$ is the second projection onto $S$.
Write
\[
 X_\lambda:=\pi^{-1}(\lambda),\qquad
 C_\lambda:=\mathcal C\cap X_\lambda\qquad(\lambda\in S)
\]
for the fibers and their curves.
Each $X_\lambda$ admits a holomorphic submersion $p_\lambda:X_\lambda\to E$
that restricts to the identity on $C_\lambda\cong E$,
and a nonsingular holomorphic foliation having $C_\lambda$ as a leaf.
The holonomy maps along the two fundamental loops are $\mathrm{id}$ and $f_\lambda$.
Thus, for $\lambda\in\mathrm U(1)$, the normal bundle $N_{C_\lambda/X_\lambda}$ is
the unitary flat line bundle corresponding to the linear parts $1,\lambda$,
and $\deg N_{C_\lambda/X_\lambda}=0$.
For such $\lambda$, this normal bundle is torsion if and only if $\lambda$ is a root of unity.

Choose a $C^\infty$ Hermitian metric $h$ on the holomorphic line bundle
$[\mathcal C]\to\mathcal X$ associated with the divisor $\mathcal C$.
Let
\[
 s_{\mathcal C}\in H^0\bigl(\mathcal X,\mathcal O_{\mathcal X}([\mathcal C])\bigr)
\]
be its canonical section with zero divisor $\mathcal C$, and set
\begin{equation}\label{gamma:radius}
 \rho:=|s_{\mathcal C}|_h^2,\qquad \rho_\lambda:=\rho|_{X_\lambda}.
\end{equation}
Locally, $\rho=|w|^2e^{-\varphi}$, where $w$ is a holomorphic local defining function for $\mathcal C$
and $\varphi$ is a smooth real-valued function.
Thus $\rho$ is smooth and nonnegative, and $\rho^{-1}(0)=\mathcal C$.

The parameter will be chosen in $\mathrm U(1)$.
We retain the family over an open annulus containing $\mathrm U(1)$, shrinking the annulus as needed.
Choose small closed tubes around the curves in the fibers, depending smoothly on the parameter.
The union of their outer boundaries over $\lambda\in\mathrm U(1)$ is compact and disjoint from $\mathcal C$,
so $\rho$ has a uniform positive lower bound there.
Rescale $h$ by a single positive constant so that $\rho>1$ on this union.
After shrinking the annulus again, $\rho>1$ on the outer boundaries for nearby parameters as well.
Restrict the total space to the interiors of the tubes, retaining the notation
$S,\mathcal X,X_\lambda,\mathcal C,C_\lambda$.
Then $\{\rho_\lambda\leq1\}$ is a compact subset of $X_\lambda$, so the sets
\[
 T_{\lambda,j}:=\{x\in X_\lambda\mid \rho_\lambda(x)<2^{-j}\},
 \qquad j=1,2,\ldots,
\]
form a basis of relatively compact neighborhoods of $C_\lambda$.

For each positive integer $j$, define $G_j\subset\mathrm U(1)$ by
\begin{equation}\label{gamma:Gj}
 G_j:=\left\{\lambda\in\mathrm U(1)\ \middle|\
 \begin{array}{l}
 \text{there exists a domain }U\text{ with }C_\lambda\subset U\Subset T_{\lambda,j}\\
 \text{such that }\partial U\text{ is }C^\infty,\text{ connected, and}\\
 \text{strongly pseudoconcave at every point}
 \end{array}\right\}.
\end{equation}
The function $\rho$ specifies the size of the neighborhoods.
The definition does not require $\partial U$ to be a level set of $\rho_\lambda$.

\begin{lemma}\label{gamma:open-dense}
For the suspension family $(C_\lambda,X_\lambda)_{\lambda\in S}$ constructed above,
each set $G_j$ defined in~\eqref{gamma:Gj} is open and dense in $\mathrm U(1)$.
Moreover, every root of unity belongs to every $G_j$.
\end{lemma}

\begin{proof}
First let $\lambda\in\mathrm U(1)$ be a root of unity.
The multiplier of $f_\lambda$ at the origin is a rational rotation, but
\[
 \deg f_\lambda^{\circ m}=2^m>1
\]
for every positive integer $m$, so $f_\lambda^{\circ m}$ is never the identity germ.
This suspension has the holomorphic retraction $p_\lambda$,
and the holonomy along one of the fundamental loops is the identity.
By Koike--Ogawa~\cite[Theorem~1.2(i)]{KoikeOgawa},
$(C_\lambda,X_\lambda)$ is therefore of finite type.
Ueda's theorem~\cite[Theorem~1 and its corollary]{Ueda} then gives arbitrarily small strongly pseudoconcave neighborhoods.

The connectedness of the boundary can also be checked from Ueda's construction.
Let $\ell$ denote the type of $(C_\lambda,X_\lambda)$.
Choosing the exponent $2$ in the construction in~\cite[\S3, no.~3]{Ueda}
yields a function $\Phi$ that is strictly plurisubharmonic off the curve.
For a suitable finite open cover $\{V_a\}_{a\in I}$ of a sufficiently small neighborhood of the curve
and a system $\{(V_a,u_a)\}_{a\in I}$ of local defining functions, we have
\[
 \Phi=|u_a|^{-2\ell}b_a
\]
on each $V_a\setminus C_\lambda$, where $b_a$ is a positive smooth function on $V_a$
with $b_a|_{C_\lambda\cap V_a}=1$.
Thus $\Phi^{-1/\ell}=|u_a|^2b_a^{-1/\ell}$ extends smoothly across the curve,
with a positive definite quadratic term in the normal direction.
For sufficiently large $c$, the level set $\{\Phi=c\}$ is diffeomorphic to the circle bundle of the normal bundle and hence is connected.
Moreover, $c-\Phi$ is a defining function along the boundary of the neighborhood $\{\Phi>c\}\cup C_\lambda$,
and its Levi form is negative in complex tangential directions.
It follows that $\lambda\in G_j$ for every $j$.

Next fix a positive integer $j$ and prove that $G_j$ is open.
Let $\lambda_0\in G_j$, and choose a domain $U\Subset T_{\lambda_0,j}$ satisfying~\eqref{gamma:Gj}.
Since $\pi$ and $\pi|_{\mathcal C}$ are submersions, we can identify nearby fibers smoothly
near the compact set $\overline U$, while mapping $C_{\lambda_0}$ to $C_\lambda$.
To do so, lift vector fields in the parameter directions to vector fields tangent to $\mathcal C$ along $\mathcal C$,
and use their flows near the compact set.
Denote the transported domain by $U_\lambda$.

These identifications preserve the smoothness and connectedness of the boundary.
The complex structures also vary smoothly, so the strict negativity of the Levi form along the compact boundary $\partial U$
persists for sufficiently small changes of $\lambda$.
The compact inclusion $\overline U\subset T_{\lambda_0,j}$ and the continuity of $\rho$ also ensure that
\[
 C_\lambda\subset U_\lambda\Subset T_{\lambda,j}
\]
persists.
Hence $G_j$ is open in the relative topology of $\mathrm U(1)$.
Since the roots of unity are dense in $\mathrm U(1)$, each $G_j$ is also dense.
\end{proof}

\begin{proof}[Proof of Theorem~\ref{thm:gamma}]
In addition to the open dense sets $G_j$ of Lemma~\ref{gamma:open-dense},
the set
\[
 \{\lambda\in\mathrm U(1)\mid\lambda^k\neq1\}
\]
is open and dense for every positive integer $k$, since its complement is finite.
As the unit circle $\mathrm U(1)$ is a compact metric space, the Baire category theorem implies that
\[
 \left(\bigcap_{j=1}^{\infty}G_j\right)
 \cap\left(\bigcap_{k=1}^{\infty}
 \{\lambda\in\mathrm U(1)\mid\lambda^k\neq1\}\right)
\]
is dense and, in particular, nonempty.
Choose an element $\lambda_*$ of this intersection and set
\[
 (C,X):=(C_{\lambda_*},X_{\lambda_*}).
\]
Identify $C$ with $E$, and write $p:X\to C$ for the holomorphic retraction $p_{\lambda_*}$.
Since $X$ was chosen as an open tubular neighborhood of the curve, it is noncompact and connected.

We have $\lambda_*\in G_j$ for every $j$.
For any open neighborhood $V$ of $C$, the inclusion $T_{\lambda_*,j}\subset V$ holds for all sufficiently large $j$.
The definition of $G_j$ for such a $j$ gives~(2).

Since $\lambda_*$ is not a root of unity, $N_{C/X}$ is nontorsion,
and $(C,X)$ is of infinite type~\cite[\S2, no.~3]{Ueda}.
On the other hand, a sufficiently small neighborhood of a curve of class~$(\beta)$
contains no relatively compact strongly pseudoconcave neighborhood of the curve~\cite[\S5, no.~2, $1^\circ$, p.~604]{Ueda}.
The basis of strongly pseudoconcave neighborhoods already constructed therefore excludes class~$(\beta)$,
so $(C,X)$ is of class~$(\gamma)$. This proves~(1).

Finally, we prove~(3).
The holonomy maps of the constructed foliation along the two fundamental loops of $C$
are $\mathrm{id}$ and $f_{\lambda_*}$.
Since there is a holomorphic retraction and $(C,X)$ is of class~$(\gamma)$,
Koike--Ogawa's theorem~\cite[Theorem~1.2(iii)]{KoikeOgawa} implies that
the multiplier of $f_{\lambda_*}$ is an irrational rotation and that $f_{\lambda_*}$ is not linearizable at the origin.
The other fundamental loop is homotopically nontrivial, and its identity holonomy has finite order.
Thus~\cite[Theorem~1.5]{KoikeOgawa} applies to any neighborhood $V$
and continuous function $\Phi:V\to(-\infty,+\infty]$ as in~(3),
and shows that $\Phi$ is bounded above on some neighborhood of $C$.
\end{proof}

We also verify the existence of a K\"ahler neighborhood asserted in the introduction.
Let $\omega_C$ be a K\"ahler form on $C$ and, using the function in~\eqref{gamma:radius}, set
\[
 \omega:=p^*\omega_C+\sqrt{-1}\,\partial\bar\partial\rho_{\lambda_*}.
\]
The local expression $\rho_{\lambda_*}=e^{-\varphi}|w|^2$ shows that, along $C$,
the second term is positive in the normal direction and vanishes in tangential and mixed directions.
The first term is semipositive and positive in tangential directions.
Thus the closed form $\omega$ is positive definite along $C$ and, by the compactness of $C$,
is a K\"ahler form on a neighborhood of $C$.
\section{Growth of plurisubharmonic functions and finite type}\label{growth:section}

Let $X,D,Y,\mathcal P_D,\tau_0,r_D$ be as in Theorem~\ref{thm:finite_growth}.
Shrink $X$ to a K\"ahler neighborhood of $Y$ and fix a K\"ahler form $\omega$.
First, take a plurisubharmonic function
$\Phi\in C^\infty(V\setminus Y,\mathbb R)$ satisfying the conditions of part~(1)
of that theorem, and let $b>0$ be the exponent in its growth bound.
Assuming that $\mathcal P_D$ is of infinite type, we show that a nonnegative
integral constructed from $\Phi$ vanishes.
A trivialization to finite order gives a metric whose curvature is small enough
to absorb the growth of the function.

Choose a neighborhood $U$ with smooth boundary such that $Y\subset U\Subset V$.
Take $c_0>0$ larger than an upper bound for $\Phi$ near $\partial U$, and choose
a smooth convex nondecreasing function $\lambda\colon\mathbb R\to\mathbb R_{\geq0}$
that vanishes for $t\leq c_0$ and equals $t-c_1$ for $t\geq c_0+1$,
where $c_1$ is a constant.
Then $u:=\lambda\circ\Phi$ is smooth, nonnegative, and plurisubharmonic;
it vanishes near $\partial U$ and equals $\Phi-c_1$ near $Y$.
Thus $\ddc u=\ddc\Phi$ near $Y$, and
\begin{equation}\label{growth:eq:growth-u}
 0\leq u\leq C r_D^{-b}
\end{equation}
holds. We fix this $U$ and $u$ throughout.

To study the Levi forms of the level hypersurfaces as well, for each positive
regular value $t$, orient the compact level hypersurface $\{u=t\}$ as the boundary
of the sublevel set $\{u<t\}$ and set
\begin{equation}\label{growth:eq:dnfs}
 F^u_{1,\omega}(t)
 :=\int_{\{u=t\}}\dc u\wedge\ddc u\wedge\omega^{n-2}.
\end{equation}
This is the function of Demailly--Nemirovski--Fu--Shaw (DNFS) type used in this paper.
Related boundary integrals occur in Demailly's framework of boundary
Monge--Amp\`ere measures \cite[\S1]{DemaillyMA} and in the work of
Nemirovski \cite{Nemirovski} and Fu--Shaw \cite[\S3]{FuShaw} on pseudoconvex domains.
We use the formulation adapted to divisor neighborhoods in \cite[\S3.3]{DNFS}.
Since $\omega$ is closed and $\dc u=0$ near the outer boundary, the same
Stokes calculation as in \cite[Lemma~3.6]{DNFS} gives
\begin{equation}\label{growth:eq:dnfs-bulk}
 F^u_{1,\omega}(t)
 =\int_{\{p\in U\setminus Y\mid u(p)<t\}}
       (\ddc u)^2\wedge\omega^{n-2}.
\end{equation}
Hence $F^u_{1,\omega}$ is nonnegative and nondecreasing.
The integrand is positive wherever the semipositive form $\ddc u$ has at least
two positive eigenvalues. Our goal is therefore to prove
\begin{equation}\label{growth:eq:target}
 \int_{U\setminus Y}(\ddc u)^2\wedge\omega^{n-2}=0.
\end{equation}

If $\mathcal P_D$ is of infinite type, then for every integer $\mu\geq1$ we can
choose a smooth metric $h_{D,\mu}$ on $[D]$ over a neighborhood of $Y$ such that,
writing its logarithmic norm and normalized curvature as
\[
 \psi_\mu:=-\log|s_D|_{h_{D,\mu}}^2,
 \qquad
 \theta_\mu:=\frac{\ii}{2\pi}\Theta_{h_{D,\mu}},
\]
we have $|\theta_\mu|_\omega\leq C_\mu r_D^{2\mu}$.
This is proved in Lemma~\ref{growth:lem:metric}.
The form $\theta_\mu$ is smooth across $Y$ and satisfies
$\theta_\mu=\ddc\psi_\mu$ on the punctured neighborhood.

In Lemma~\ref{growth:lem:mass}, cutoffs defined using $\psi_\mu$ and two integrations
by parts replace $\ddc u$, for which no bound is available, by the upper bound
for $u$ and allow us to use the smallness of the curvature.
Fixing a single metric with $\mu>b+1$ then gives \eqref{growth:eq:target}.
For the logarithmic norm of a smooth metric, \cite[Proposition~3.7]{DNFS}
expresses the limit of the boundary integral as an intersection number.
Here Lemma~\ref{growth:lem:mass} computes the limit for a general $u$.

We first turn a trivialization to finite order into a metric of small curvature.
No sign condition is imposed on the curvature.

\begin{lemma}\label{growth:lem:metric}
Let $X,D,Y,\mathcal P_D,r_D,\omega$ be as in this section, and suppose that the
comparison invertible sheaf $\mathcal P_D$ is of infinite type.
For every integer $\mu\geq1$, there is a smooth Hermitian metric $h_{D,\mu}$
on $[D]$ over a neighborhood of $Y$.
On the punctured neighborhood, set
\[
 \psi_\mu:=-\log|s_D|_{h_{D,\mu}}^2
\]
and denote the normalized curvature of the metric by
$\theta_\mu:=\dfrac{\ii}{2\pi}\Theta_{h_{D,\mu}}$.
Then $\theta_\mu=\ddc\psi_\mu$, and there are positive constants $c_\mu,C_\mu$
for which the estimates
\begin{equation}\label{growth:eq:metric-estimates}
 \begin{gathered}
 c_\mu r_D^2\leq e^{-\psi_\mu}\leq C_\mu r_D^2,\\
 |d\psi_\mu|_\omega^2\leq C_\mu r_D^{-2},
 \qquad
 |\theta_\mu|_\omega\leq C_\mu r_D^{2\mu}
 \end{gathered}
\end{equation}
hold sufficiently near $Y$.
\end{lemma}

\begin{proof}
Set $\mathcal I_D:=\mathcal O_X(-D)$, and let $m_{\max}$ be the maximum
multiplicity of the irreducible components of $D$.
For every integer $q\geq1$,
\begin{equation}\label{growth:eq:cofinal}
 \mathcal I_Y^{m_{\max}q}\subset\mathcal I_D^q\subset\mathcal I_Y^q.
\end{equation}
Take $q:=2\mu+1$.
By the assumption of infinite type,
$\mathcal P_D|_{Y_{m_{\max}q-1}}$ admits a generating section extending $\tau_0$.
Restricting this section shows that $[D]\otimes\widetilde N_D^{-1}$ is also
trivial on the nonreduced complex space $(Y,\mathcal O_X/\mathcal I_D^q)$.

Apply \cite[Lemma~5.1]{FPLB} to this line bundle and the ideal $\mathcal I_D$
at order $q$.
Writing $\mathcal A_X^{0,1}$ for the sheaf of smooth $(0,1)$-forms, we obtain,
over a neighborhood $V_\mu$ of $Y$, a smooth Hermitian metric $h$ on the
comparison line bundle and
$\eta_q\in\Gamma(V_\mu,\mathcal I_D^q\mathcal A_X^{0,1})$ satisfying
\[
 \ii\Theta_h=d(\eta_q+\overline{\eta_q}).
\]
Let $h_{D,\mu}$ be the tensor product of $h$ with the flat metric on $\widetilde N_D$.
Then $\theta_\mu=\frac1{2\pi}d(\eta_q+\overline{\eta_q})$.
Choose a local defining system $\{(V_j,w_j)\}_{j=1}^{N}$ for $D$ on a neighborhood
of $Y$, with $V_j\subset V_\mu$,
$w_j\in\mathcal O_{V_j}(V_j)$, and $\operatorname{div}(w_j)=D|_{V_j}$.
On each $V_j$, we can write $\eta_q=w_j^q\beta_j$ for a smooth $(0,1)$-form $\beta_j$.
Hence
\[
 d\eta_q=q w_j^{q-1}dw_j\wedge\beta_j+w_j^q d\beta_j.
\]
It follows that $|\theta_\mu|_\omega\leq C_\mu|w_j|^{q-1}$ sufficiently near $Y$.
Since $Y$ is compact and $r_D\asymp|w_j|$,
\[
 |\theta_\mu|_\omega\leq C_\mu r_D^{q-1}
 =C_\mu r_D^{2\mu}.
\]

The remaining two estimates follow from the smoothness of the metric.
Its ratio to the reference metric is bounded above and below by positive constants
near $Y$. Locally, $r_D\asymp|w_j|$ and
$\psi_\mu=-\log|w_j|^2+\text{a smooth function}$, so
$|d\psi_\mu|_\omega\leq C_\mu|w_j|^{-1}\leq C_\mu r_D^{-1}$.
No nonvanishing assumption on the differentials of the local defining functions is needed.
\end{proof}

Using a cutoff to interpolate the logarithm of the ratio of $h_{D,\mu}$ to the
reference metric $h_{D,0}$, extend $h_{D,\mu}$ to a neighborhood of $\overline U$
while keeping it unchanged near $Y$.
We denote this extension by $h_{D,\mu}$ as well.
The neighborhood and the constants in the estimates may depend on $\mu$.

The next lemma combines the small curvature obtained from the formal comparison
with the growth bound for $u$.
It suffices to choose one metric of sufficiently high order.

\begin{lemma}\label{growth:lem:mass}
Let $X,D,Y,r_D,\omega$ be as in Section~\ref{growth:section}.
Choose a neighborhood $U$ with smooth boundary such that $Y\subset U\Subset X$,
and let $u$ be a smooth nonnegative plurisubharmonic function on $U\setminus Y$
that vanishes near $\partial U$.
Suppose that $u=O(r_D^{-b})$ near $Y$ for some $b>0$.
If there are an integer $\mu>b+1$ and a smooth metric $h_{D,\mu}$ on $[D]$
over a neighborhood of $\overline U$ such that
$\psi_\mu=-\log|s_D|_{h_{D,\mu}}^2$ and
$\theta_\mu=\dfrac{\ii}{2\pi}\Theta_{h_{D,\mu}}$
satisfy \eqref{growth:eq:metric-estimates}, then
\begin{equation}\label{growth:eq:mass-zero}
 \int_{U\setminus Y}(\ddc u)^2\wedge\omega^{n-2}=0.
\end{equation}
\end{lemma}

\begin{proof}
Fix $\mu$ and the metric. All integrals whose domains are omitted are taken
over $U\setminus Y$.

We first cut off near $Y$ and integrate by parts.
Choose a smooth nondecreasing function $\chi\colon\mathbb R\to[0,1]$ such that
$\chi(t)=0$ for $t\leq-1$ and $\chi(t)=1$ for $t\geq1$, and set
\begin{equation}\label{growth:eq:cutoff-mass}
 G_\mu(s):=\int\chi(s-\psi_\mu)(\ddc u)^2\wedge\omega^{n-2}.
\end{equation}
The cutoff vanishes near $Y$, and $\ddc u=0$ near the outer boundary.
Thus the integrand has compact support in $U\setminus Y$.
Nonnegativity and the monotone convergence theorem give
\begin{equation}\label{growth:eq:total-mass}
 0\leq G_\mu(s)\nearrow
 \int_{U\setminus Y}(\ddc u)^2\wedge\omega^{n-2}
 \qquad(s\to+\infty).
\end{equation}
At this stage, we do not assume that the total integral is finite.

Since $\omega$ is closed, integration by parts gives
\begin{equation}\label{growth:eq:first-ibp}
 \begin{aligned}
 G_\mu(s)
 &=\int u\,\ddc\bigl(\chi(s-\psi_\mu)\bigr)
               \wedge\ddc u\wedge\omega^{n-2}\\
 &=\int u\bigl(\chi''\,d\psi_\mu\wedge\dc\psi_\mu
                  -\chi'\theta_\mu\bigr)
               \wedge\ddc u\wedge\omega^{n-2}.
 \end{aligned}
\end{equation}
Here $\chi',\chi''$ are evaluated at $s-\psi_\mu$.
The right-hand side still contains $\ddc u$, for which no upper bound is available.
We integrate by parts once more to replace it with $u$, whose upper bound is known.
The key point is that the small curvature $\theta_\mu$ then also appears in the first term.

The supports of $\chi',\chi''$ are contained in the band $|\psi_\mu-s|\leq1$.
Using the same $\chi$, define a nonnegative cutoff equal to $1$ on this band by
\[
 \kappa(t):=\chi(2-t)-\chi(-2-t),\qquad
 \kappa_s:=\kappa(\psi_\mu-s).
\]
Then $0\leq\kappa_s\leq1$; it equals $1$ where $|\psi_\mu-s|\leq1$
and vanishes where $|\psi_\mu-s|\geq3$.

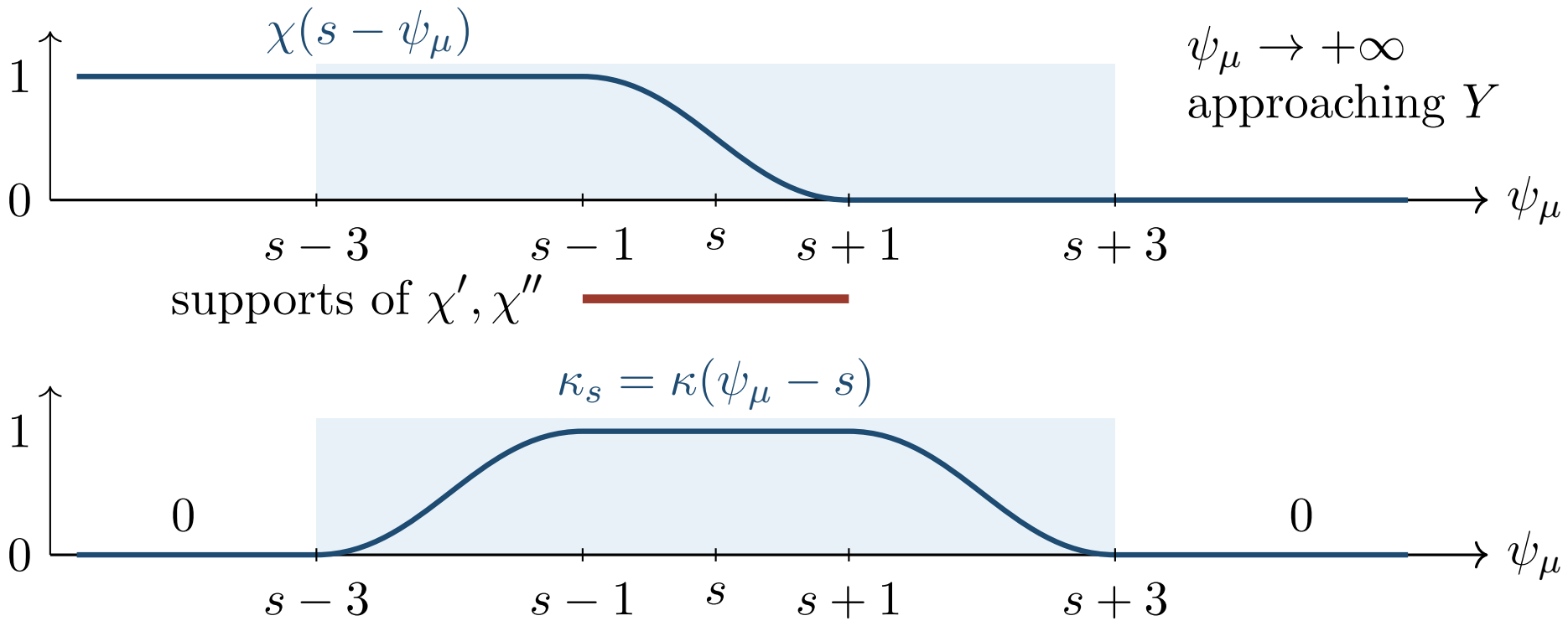
\begin{figure}[H]
\centering
\begin{tikzpicture}[x=1.05cm,y=.65cm,font=\small]
 \fill[paleblue] (2,0) rectangle (8,1.65);
 \draw[->,semithick] (0,0)--(10.8,0) node[right] {$\psi_\mu$};
 \draw[->] (0,0)--(0,2.05);
 \node[left] at (0,1.5) {$1$};
 \node[left] at (0,0) {$0$};
 \draw[inkblue,very thick] (.2,1.5)--(4,1.5)
  .. controls (4.8,1.5) and (5.2,0) .. (6,0)--(10.2,0);
 \node[inkblue,above] at (2.4,1.5) {$\chi(s-\psi_\mu)$};
 \foreach \x/\lab in {2/{s-3},4/{s-1},5/s,6/{s+1},8/{s+3}}
  {\draw (\x,.08)--(\x,-.08);\node[below] at (\x,-.12) {$\lab$};}
 \node[anchor=west,align=left] at (8.4,1.5) {$\psi_\mu\to+\infty$\\approaching $Y$};
 \draw[warmred,line width=2pt] (4,-1.2)--(6,-1.2);
 \node[anchor=east] at (3.85,-1.2) {supports of $\chi',\chi''$};
 \begin{scope}[yshift=-2.8cm]
  \fill[paleblue] (2,0) rectangle (8,1.65);
  \draw[->,semithick] (0,0)--(10.8,0) node[right] {$\psi_\mu$};
  \draw[->] (0,0)--(0,2.05);
  \node[left] at (0,1.5) {$1$};
  \node[left] at (0,0) {$0$};
  \draw[inkblue,very thick] (.2,0)--(2,0)
   .. controls (2.8,0) and (3.2,1.5) .. (4,1.5)--(6,1.5)
   .. controls (6.8,1.5) and (7.2,0) .. (8,0)--(10.2,0);
  \node[inkblue,above] at (5,1.55) {$\kappa_s=\kappa(\psi_\mu-s)$};
  \foreach \x/\lab in {2/{s-3},4/{s-1},5/s,6/{s+1},8/{s+3}}
   {\draw (\x,.08)--(\x,-.08);\node[below] at (\x,-.12) {$\lab$};}
  \node[above] at (1,.07) {$0$};
  \node[above] at (9.4,.07) {$0$};
 \end{scope}
\end{tikzpicture}
\caption{Schematic graphs of the cutoff functions. The horizontal axes are aligned
at the same values of $\psi_\mu$. The region where the lower cutoff equals $1$
contains the supports of the derivatives of the upper cutoff.}
\label{growth:fig:cutoffs}
\end{figure}

Denote the band containing the support of $\kappa_s$ and an upper bound for $u$
on this band by
\[
 A_\mu(s):=\{p\in U\setminus Y\mid|\psi_\mu(p)-s|\leq3\},
 \qquad M_\mu(s):=1+\sup_{A_\mu(s)}u.
\]
For sufficiently large $s$, the band is compact in $U\setminus Y$, and
\eqref{growth:eq:metric-estimates} gives
\begin{equation}\label{growth:eq:band-estimates}
 r_D^2\asymp_\mu e^{-s},\qquad
 |d\psi_\mu\wedge\dc\psi_\mu|_\omega\leq C_\mu e^s,\qquad
 |\theta_\mu|_\omega\leq C_\mu e^{-\mu s}.
\end{equation}
Here $\asymp_\mu$ means that the ratio is bounded above and below by positive
constants independent of $s$.

We use $\kappa_s$ to bound the two terms in \eqref{growth:eq:first-ibp} from above.
As shown in Figure~\ref{growth:fig:cutoffs}, $\kappa_s=1$ on the supports of
$\chi',\chi''$. Since both derivatives are bounded,
\[
 |\chi''(s-\psi_\mu)|\leq C\kappa_s,
 \qquad 0\leq\chi'(s-\psi_\mu)\leq C\kappa_s.
\]
Moreover, $d\psi_\mu\wedge\dc\psi_\mu\geq0$, and
\eqref{growth:eq:band-estimates} gives
$-C_\mu e^{-\mu s}\omega\leq\theta_\mu\leq C_\mu e^{-\mu s}\omega$
on the band. Hence, as an inequality of real $(1,1)$-forms,
\[
 \chi''d\psi_\mu\wedge\dc\psi_\mu-\chi'\theta_\mu
 \leq C_\mu\kappa_s
       \bigl(d\psi_\mu\wedge\dc\psi_\mu+e^{-\mu s}\omega\bigr).
\]
Again, $\chi',\chi''$ are evaluated at $s-\psi_\mu$.
Multiply both sides by the nonnegative function $u$, take the wedge product
with $\ddc u\wedge\omega^{n-2}$, and integrate.
The inequality is preserved because $\ddc u\geq0$.
Using $u\leq M_\mu(s)$ on the band, we obtain
\begin{equation}\label{growth:eq:split-estimate}
 \begin{aligned}
 0\leq G_\mu(s)
 &\leq C_\mu M_\mu(s)
       \int\kappa_s\,d\psi_\mu\wedge\dc\psi_\mu
                    \wedge\ddc u\wedge\omega^{n-2}\\
 &\quad+C_\mu M_\mu(s)e^{-\mu s}
       \int\kappa_s\,\ddc u\wedge\omega^{n-1}.
 \end{aligned}
\end{equation}
We now remove $\ddc u$ from both integrals on the right-hand side.

The identities $\theta_\mu=\ddc\psi_\mu$ and
$\dc\kappa_s\wedge\dc\psi_\mu=0$ give
\[
 \dc\bigl(\kappa_s\,d\psi_\mu\wedge\dc\psi_\mu\bigr)
 =-\kappa_s\,\dc\psi_\mu\wedge\theta_\mu.
\]
Applying $d$ and using $d\theta_\mu=0$, we obtain
\begin{equation}\label{growth:eq:second-identity}
 \ddc\bigl(\kappa_s\,d\psi_\mu\wedge\dc\psi_\mu\bigr)
 =-\kappa'(\psi_\mu-s)\,d\psi_\mu\wedge\dc\psi_\mu\wedge\theta_\mu
  -\kappa_s\theta_\mu^2.
\end{equation}
The $\kappa'$ term arises in the transition bands
$1<|\psi_\mu-s|<3$ at the two ends in Figure~\ref{growth:fig:cutoffs}.
This term remains because the integral is taken over the entire support of $\kappa_s$.
Both terms on the right-hand side contain the curvature and can therefore be estimated together.

\begin{samepage}
Integration by parts for compactly supported forms and
\eqref{growth:eq:band-estimates} give
\begin{equation}\label{growth:eq:p-estimate}
 \begin{aligned}
 0&\leq\int\kappa_s\,d\psi_\mu\wedge\dc\psi_\mu
                   \wedge\ddc u\wedge\omega^{n-2}\\
  &=\int u\,\ddc\bigl(\kappa_s\,d\psi_\mu\wedge\dc\psi_\mu\bigr)
                   \wedge\omega^{n-2}\\
  &\leq C_\mu M_\mu(s)e^{-(\mu-1)s}.
 \end{aligned}
\end{equation}
\end{samepage}
The last estimate uses the fact that the volume of the band is bounded by the
finite volume of the fixed neighborhood $U$.

For the other integral, the same $\kappa_s$ and the identity
\[
 \ddc\kappa_s
 =\kappa''(\psi_\mu-s)\,d\psi_\mu\wedge\dc\psi_\mu
   +\kappa'(\psi_\mu-s)\theta_\mu
\]
give
\begin{equation}\label{growth:eq:trace-estimate}
 0\leq\int\kappa_s\,\ddc u\wedge\omega^{n-1}
 =\int u\,\ddc\kappa_s\wedge\omega^{n-1}
 \leq C_\mu M_\mu(s)e^s.
\end{equation}
Substituting these estimates into \eqref{growth:eq:split-estimate}, we obtain
\begin{equation}\label{growth:eq:key-estimate}
 0\leq G_\mu(s)\leq C_\mu e^{-(\mu-1)s}M_\mu(s)^2.
\end{equation}

Finally, we apply the growth bound for $u$.
The bound $u=O(r_D^{-b})$ implies
$M_\mu(s)\leq C_\mu e^{bs/2}$ on the band. Thus
\[
 0\leq G_\mu(s)
 \leq C_\mu e^{-(\mu-1-b)s}\longrightarrow0
 \qquad(s\to+\infty),
\]
where the limit follows from $\mu>b+1$.
Equation~\eqref{growth:eq:total-mass} now implies \eqref{growth:eq:mass-zero}.
\end{proof}

The function $u$ used in the proof of Theorem~\ref{thm:finite_growth}(1)
tends to $+\infty$ as $p\to Y$.
In this case, \eqref{growth:eq:dnfs-bulk} and \eqref{growth:eq:total-mass} give
\begin{equation}\label{growth:eq:common-limit}
 \lim_{\substack{t\to+\infty\\t\text{ regular}}}F^u_{1,\omega}(t)
 =\int_{U\setminus Y}(\ddc u)^2\wedge\omega^{n-2}
 =\lim_{s\to+\infty}G_\mu(s)=0.
\end{equation}

\begin{proof}[Proof of Theorem~\ref{thm:finite_growth}]
We first prove~(1).
Suppose that the comparison invertible sheaf $\mathcal P_D$ is of infinite type.
For the function $u$ constructed at the beginning of this section, fix an integer
$\mu>b+1$ and apply Lemmas~\ref{growth:lem:metric} and~\ref{growth:lem:mass}.
Lemma~\ref{growth:lem:mass} gives
$\int_{U\setminus Y}(\ddc u)^2\wedge\omega^{n-2}=0$.
The integrand is smooth and nonnegative, so it vanishes pointwise.
Since $\ddc u\geq0$,
\[
 (\ddc u)^2\wedge\omega^{n-2}=0
 \quad\Longrightarrow\quad
 \rank_{\mathbb C}(\ddc u)\leq1.
\]
This contradicts $\ddc u=\ddc\Phi$ and
$\rank_{\mathbb C}(\ddc\Phi)\geq2$ near $Y$.

For~(2), note that $r_Y$ is comparable to the distance to $Y$.
If $\operatorname{type}(Y,X)=\ell<+\infty$, Ueda's existence theorem
\cite[Theorem~1]{Ueda} shows that every $b>\ell$ belongs to the set whose infimum
is taken in Theorem~\ref{thm:finite_growth}(2).
If a function as in part~(2) existed with $0<b<\ell$ and $\Phi=O(r_Y^{-b})$,
choose $b<c<\ell$. Then $\Phi=o(r_Y^{-c})$, contradicting Ueda's constancy theorem
\cite[Theorem~2]{Ueda}.
Thus the infimum is $\ell$.
In the case of infinite type, the set is empty by~(1).
\end{proof}

The only formal information used in the proof of Theorem~\ref{thm:finite_growth}(1)
is a trivialization to one sufficiently high finite order.
The proof does not compare metrics at different orders or require convergence
of a formal trivialization.
All integrals are taken in a relatively compact neighborhood.

Dropping the rank assumption, the same vanishing of the integral gives the following consequence.

\begin{corollary}\label{growth:cor:vanishing}
Let $X,D,Y,\mathcal P_D,r_D,\omega$ be as in Section~\ref{growth:section}, and suppose
that the comparison invertible sheaf $\mathcal P_D$ is of infinite type.
Suppose that a smooth plurisubharmonic function $\Phi$ on a punctured neighborhood
of $Y$ satisfies
\[
 \Phi\longrightarrow+\infty\quad(p\to Y),
 \qquad \Phi\leq C r_D^{-b}
\]
for some $b>0$ and $C>0$.
Then $\rank_{\mathbb C}(\ddc\Phi)\leq1$ on $V_0\setminus Y$ for a sufficiently
small neighborhood $V_0$ of $Y$, and for every sufficiently large regular value $t$,
the level set $\{p\in V_0\setminus Y\mid\Phi(p)=t\}$ is a compact Levi-flat hypersurface.
\end{corollary}

\begin{proof}
As in the proof of Theorem~\ref{thm:finite_growth}(1), the modified function $u$
satisfies \eqref{growth:eq:mass-zero}, and $\rank_{\mathbb C}(\ddc u)\leq1$.
For each positive regular value $t$, \eqref{growth:eq:dnfs-bulk} gives
$F^u_{1,\omega}(t)=0$. Hence the nonnegative boundary density
$\dc u\wedge\ddc u\wedge\omega^{n-2}$ vanishes pointwise on $\{u=t\}$.
Applying the pointwise calculation in
\cite[proof of Corollary~3.8(ii), equation~(6) and following]{DNFS} to $u$
shows that this density is a positive factor times the trace of the Levi form on the
complex tangent space $\operatorname{Ker}(\partial u)$.
The semipositive Levi form therefore vanishes, and the level hypersurface is Levi-flat.

Choose $Y\subset V_0\Subset U$ so that $u=\Phi-c_1$ on $V_0\setminus Y$.
Since $u$ is bounded on $\overline U\setminus V_0$, sufficiently high level sets
of $\Phi$ agree with positive level sets of $u$.
These levels are compact because $u\to+\infty$ near $Y$ and $u=0$ near the outer boundary.
\end{proof}

\end{document}